\documentclass[11pt,a4paper]{article}
\usepackage{lmodern,amsmath,amssymb,amsthm,mathtools}
\usepackage[margin=24mm,headheight=16pt,headsep=6mm,footskip=12mm]{geometry}
\usepackage{xcolor,fancyhdr}
\definecolor{navy}{HTML}{153952}
\definecolor{green}{HTML}{006861}
\usepackage[colorlinks,linkcolor=green,urlcolor=green,citecolor=green]{hyperref}

\hypersetup{pdftitle={A quasi-complete (LF)-space that is not complete},
pdfauthor={Angela A. Albanese, José Bonet, Leonhard Frerick, Alfred Peris, Sven-Ake Wegner, Jochen Wengenroth}}
\newcommand{\N}{\mathbb N}
\newcommand{\K}{\mathbb K}
\newcommand{\tr}{\operatorname{Tr}}
\newcommand{\cs}{\operatorname{cs}}
\newcommand{\Eh}{\widehat E}

\newcommand{\pair}[2]{\langle #1,#2\rangle}
\newcommand{\head}[1]{\par\smallskip{\bfseries#1}\enspace}
\newcommand{\topic}[1]{\section*{#1}}
\newcommand{\cut}[1]{\mathbf1_{#1}}

\newcommand{\dd}{\partial}

\begin{document}
\thispagestyle{plain}
\begin{center}
{\LARGE A quasi-complete (LF)-space that is not complete\par}
\bigskip
Angela A. Albanese \quad Jos\'e Bonet \quad Leonhard Frerick\\[4pt]
Alfred Peris \quad Sven-Ake Wegner \quad Jochen Wengenroth
\end{center}
\begin{abstract}
In 1955 Grothendieck asked whether an (LF)-space is complete whenever
all its closed bounded subsets are complete. We answer this question
in the negative over both the real and the complex field. We construct
a Hausdorff locally convex inductive limit $E$ of a sequence of separable Fr\'echet
spaces in which every bounded Cauchy net converges. An explicit Cauchy
net with no bounded tail converges in the completion to a point outside
$E$. The image of $E$ has algebraic codimension one in its completion.
The completion fails to be bornological, and its bornologification is
topologically isomorphic to $E\times\K$, where $\K$ is the scalar field.
\end{abstract}
\section*{Preamble. Origin of the construction and AI disclosure}

The starting point was the zero-sum construction in Sections~7--10 of
our preprint~\cite{LB}. On 19 December 2026 Gabriel Navarro obtained
that example in a separate conversation with OpenAI's ChatGPT.
Alfred Peris had supplied Navarro with the completeness problem for
regular (LB)-spaces and four references, the papers of Dierolf and
Doma\'nski~\cite{DD93,DD95}, the paper of Frerick and
Wengenroth~\cite{FW} and the survey of Bierstedt and Bonet~\cite{BB}.
We included the example in the second version of~\cite{LB}.

Peris then asked ChatGPT to investigate Grothendieck's original question
about quasi-complete (LF)-spaces. Using the constructions in~\cite{LB},
ChatGPT developed the example and the proof presented here. The essential
change was to find a Cauchy net with no bounded tail, while retaining enough control
over bounded sets to prove quasi-completeness. ChatGPT also assisted in
the preparation of this manuscript.

\head{Formal verification.}
ChatGPT generated a Lean~4 formalization of the construction over
$\mathbb R$ and $\mathbb C$. The Lean kernel checked the proofs using
Lean~4.19.0 and Mathlib v4.19.0. The statements
\texttt{LF9.manuscript\_real} and \texttt{LF9.manuscript\_complex}
in \texttt{Result.lean} include the inductive-limit presentation,
separability of the steps, quasi-completeness, failure of completeness,
the dimension of the quotient and the assertions about bornologicity.
The theorem \texttt{LF9.no\_bounded\_tail} concerns the explicit net.
The sources, verification log and instructions for reproducing the
verification are included in~\cite{Lean}.

The formalization of Section~5 uses a slightly coarser estimate than
\eqref{eq:cut}. It bounds the two edge terms together by
$(r+P)\sum_{s<r+1}\|b_s\|_{\gamma_s}$, which tends to zero along the translated net
for fixed $r,P$. The formal proof works with points in the closure of a bounded set
in the completion. The preliminary argument in the introduction about arbitrary
(LB)-spaces lies outside the formalization.

\head{Structure of the proof.} Sections~1--2 construct a Cauchy net with limit $\xi\in\Eh\setminus E$. Sections~3--4 show that $\Eh=E\oplus\K\xi$ algebraically. Section~5 proves that every bounded Cauchy net in $E$ converges in $E$. These conclusions give a negative answer to Question~9. Section~6 treats the bornologification of $\Eh$.
\newpage
\section*{Introduction}
In Chapter~II of his memoir on topological tensor products,
Grothendieck~\cite[Question~9, p.~137]{Gro} asked
\begin{quote}\itshape
Un espace (LF) dont les parties born\'ees et ferm\'ees sont compl\`etes,
est-il complet~?
\end{quote}
In current terminology, is every quasi-complete (LF)-space complete?
A related question asks whether every regular (LF)-space is complete
\cite[Problem~1, p.~78]{Bie}. Regularity means that each bounded set
is contained and bounded in some step. For the history of the two
questions see \cite[\S1]{W}, and for the (LB) case see
\cite[p.~182]{BB} and \cite[p.~509]{FW}. Wengenroth
\cite[Theorem~3.3]{Wen} proved completeness for regular inductive
limits of Fr\'echet--Montel spaces.

The regular (LB)-spaces in~\cite{LB} admit nonconvergent Cauchy
sequences. Every Cauchy sequence is bounded, so its closure is a
closed bounded set. The examples in~\cite{LB} therefore fail to be quasi-complete.

\head{Theorem.} Over $\K=\mathbb R$ or $\mathbb C$ there exists a Hausdorff (LF)-space $E$ with separable Fr\'echet steps that is quasi-complete but not complete. Its Hausdorff completion $\Eh$ satisfies
\[
                     \dim_{\K}(\Eh/E)=1 .
\]
Recall that $E$ is quasi-complete if and only if every Cauchy net in $E$ with bounded range converges in $E$. Indeed, the closure of a bounded set is bounded. Conversely, a net in a closed set that converges in $E$ has its limit in that set.

\head{Conventions.} 
We use the locally convex inductive-limit topology throughout, without
assuming strictness. A seminorm is continuous precisely when its
restriction to each step is continuous. We write $\Eh$ for the
Hausdorff completion of $E$ and identify $E$ with its canonical image.
For locally convex spaces see \cite{Jar81,Kot69,MV}, and for
inductive limits and bornologification see
\cite[\S\S6.2 and 8.6]{BPC87}.

\head{Why Banach steps cannot suffice.} Suppose $X=\operatorname{ind}_n X_n$ has Banach steps, with unit balls $B_n$. Give $X'$ the metrizable topology generated by the seminorms $f\mapsto\|f|_{X_n}\|$. A bounded set $A$ for this topology is equicontinuous on $X$, since $x\mapsto\sup_{f\in A}|f(x)|$ is continuous on every step. This seminorm extends to $\widehat X$, so for each $\xi\in\widehat X$ the functional $f\mapsto\widehat f(\xi)$ is bounded on bounded sets. It is continuous by metrizability. Each restriction seminorm dominates the preceding ones up to constants, so
\[
             |\widehat f(\xi)|\le C\sup_{x\in B_n}|f(x)|\qquad(f\in X')
\]
for some $C,n$. Hahn--Banach separation gives $\xi\in\overline{CB_n}^{\,\widehat X}$. If $X$ is quasi-complete, the closure of $CB_n$ in $X$ is complete and hence closed in $\widehat X$. Thus $\xi\in X$.

\head{Idea of the construction.} In the zero-sum example obtained by Gabriel Navarro, each Banach step is isomorphic to $\ell^1$. The key estimate splits a difference into two terms and bounds them in different steps. We adapt this argument to a net. Each vertex $(a,c,h)$ has exactly two levels, $a$ and $c$, at which it can exchange mass. The second level allows us to connect vertices with different first levels. The index $h$ controls the cost of the second exchange.

For example, the arrows below indicate the common level of each exchange.
\[
 (2,7,9)\ \xleftrightarrow{\ \color{green}2\ }\ (2,12,30)\
 \xleftrightarrow{\ \color{green}12\ }\ (5,12,30)\
 \xleftrightarrow{\ \color{green}5\ }\ (5,8,11).
\]
In the proof we replace 30 and 12 by parameters $H$ and $t$, respectively. We let $H$ tend to infinity with $t$ fixed, then let $t$ tend to infinity.
\newpage
\topic{1. Vertices, edges and Fr\'echet steps}
Let $V=\{v=(a,c,h)\in\N^3:1\le a<c<h\}$, with $\N=\{1,2,\ldots\}$. Define
\[
 d_i(v)=\begin{cases}
 a&i\le a,\\ c&a<i\le c,\\ h&i>c,
 \end{cases}
 \qquad V_r=\{(a,c,h)\in V:r=a\ \text{or}\ r=c\}.
\]
Thus $d_i(v)$ is nondecreasing in $i$. On $V_r$ we have $d_i\le r$ for $i\le r$, and $d_{r+1}$ equals the next entry of the triple. Only $a$ and $c$ are exchange levels. The last entry $h$ is a weight.

For each $r$ take all ordered pairs $I_r=\{(v,w)\in V_r^2:v\ne w\}$. The layers are disjoint, so the same ordered pair in two different layers represents two distinct edges. Let $x=(u,(b_r)_r)$ be a scalar array on the vertices and edges. Write
\[
 \gamma_r(v,w)=d_{r+1}(v)^{-1}+d_{r+1}(w)^{-1},\qquad
 \dd b_r=\sum_{(v,w)\in I_r} b_r(v,w)(\delta_v-\delta_w),
 \qquad \Phi_i x=u+\sum_{r<i}\dd b_r .
\]
Here $\delta_v$ denotes the coordinate vector at $v$. We require $\|b_r\|_{\gamma_r}=\sum_{I_r}\gamma_r|b_r|<\infty$ for each $r$. At a fixed $v\in V_r$ the sum of the absolute values of the incident edge coefficients is at most $d_{r+1}(v)\|b_r\|_{\gamma_r}$. This defines the divergence coordinatewise. We write $\|y\|_{d_i}=\sum_{v\in V}d_i(v)|y(v)|$ and use $\|\cdot\|_1$ for unweighted sums.

\head{The steps.} For $k\ge n$ set
\begin{align}
 q_n(b)&=\sum_{r<n}\|b_r\|_{\gamma_r}+\sum_{r\ge n}r^{-1}\|b_r\|_1,\nonumber\\
 p_{n,k}(x)&=q_n(b)+\sum_{i=n}^k\|\Phi_i x\|_{d_i}.
 \label{eq:step}
\end{align}
Let $E_n$ consist of the arrays for which these expressions are finite for every $k\ge n$, with the topology defined by the increasing sequence of norms $(p_{n,k})_{k\ge n}$. For $n\le i\le k$,
\[
 \|\Phi_i x\|_{d_i}\le\|\Phi_k x\|_{d_k}
         +2\sum_{i\le r<k}r\|b_r\|_1 .
\]
Indeed $\Phi_i=\Phi_k-\sum_{i\le r<k}\dd b_r$, and $d_i\le r$ at both ends of each such edge. Thus $p_{n,k}$ is equivalent, for fixed $n,k$, to $q_n+\|\Phi_k\|_{d_k}$.

\head{Completeness.} Let $(x_j)$ be a Cauchy sequence in $E_n$. The edge arrays converge to some $b$ in the weighted $\ell^1$ space defined by $q_n$, and $\Phi_i x_j\to y_i$ in $\ell^1(V,d_i)$ for each $i\ge n$. Passing to the limit coordinatewise gives $y_{i+1}=y_i+\dd b_i$. Set $u=y_n-\sum_{r<n}\dd b_r$. Then $x=(u,b)$ satisfies $\Phi_i x=y_i$ for all $i\ge n$, and $x_j\to x$ in every defining norm. Hence $E_n$ is a Fr\'echet space.

\head{Density.} For density, fix $k$ and approximate $b$ and $\Phi_k$ by finite arrays in their two norms. Recover the finite diagonal by subtracting the first $k-1$ divergences. The preceding equivalence proves density for $p_{n,k}$, and the seminorms increase with $k$. Approximating the finitely many coefficients by rational or complex rational numbers gives separability.

\head{A distinction concerning summability.} For $x\in E_n$, each $\Phi_i x$ with $i\ge n$ is absolutely summable. The original vertex array $u$ need not be. We will therefore define the trace using $\Phi_n x$.%
\newpage
\topic{2. The inductive limit and its missing point}
Since $\gamma_n\le2$, $q_{n+1}\le\max(1,2n)q_n$. All the terms involving $\Phi_i$ in $p_{n+1,k}$ already occur in $p_{n,k}$. We therefore have continuous inclusions and form $E=\operatorname{ind}_n E_n$. Every map $x\mapsto b_r$ into $\ell^1(I_r,\gamma_r)$ is continuous on each step, hence on $E$. All scalar coordinates of $u$ and $\Phi_i x$ are continuous as well. On $E_m$ use $u=\Phi_m x-\sum_{r<m}\dd b_r$ and the estimate for incident edges in Section~1. They separate points, so $E$ is Hausdorff.

\head{Trace.} On $E_n$ define $\tr x=\sum_{v\in V}(\Phi_n x)(v)$. Passing from $n$ to $n+1$ adds $\dd b_n$ with $b_n\in\ell^1(I_n)$, whose total is zero. This yields a continuous functional on $E$.

\head{The estimate at one level.} Let $e_v$ be a vertex unit vector and $e^r_{vw}$ the unit vector on the indicated edge. Write $\cs(E)$ for the continuous seminorms on $E$. Fix $p\in\cs(E)$ and choose $k_m\ge m$ and $C_m\ge1$ with $p|_{E_m}\le C_m p_{m,k_m}$. For $r\ge k_1$ and distinct $v,w\in V_r$ we have
\begin{equation}
 p(e_v-e_w)\le C_1/r+C_{r+1}\big(d_{r+1}(v)^{-1}+d_{r+1}(w)^{-1}\big).
 \label{eq:bridge}
\end{equation}
Indeed, split $e_v-e_w=e^r_{vw}+(e_v-e_w-e^r_{vw})$. We have $p_{1,k_1}(e^r_{vw})=1/r$ because $r\ge k_1$. For the second term, $\Phi_i(e_v-e_w-e^r_{vw})=0$ for every $i\ge r+1$, so its norm in $p_{r+1,k_{r+1}}$ is precisely $\gamma_r(v,w)$. The estimate also holds trivially if $v=w$.

\head{Comparing different levels.} For $v\in V_r$, $w\in V_s$ and $r,s\ge k_1$, take $t>\max(r,s)$ and $H>t$. Apply the triangle inequality along the following path
\[
 e_v\ \xleftrightarrow{\ r\ }\ e_{(r,t,H)}\ \xleftrightarrow{\ t\ }\ e_{(s,t,H)}\ \xleftrightarrow{\ s\ }\ e_w
\]
with levels $r,t,s$. First let $H\to\infty$ with $t$ fixed, then $t\to\infty$. The terms $2C_{t+1}/H$, $C_1/t$ and $(C_{r+1}+C_{s+1})/t$ disappear. Thus
\begin{equation}
 p(e_v-e_w)\le \eta_p(r,v)+\eta_p(s,w),\qquad
 \eta_p(r,v)=C_1/r+C_{r+1}/d_{r+1}(v).
 \label{eq:eta}
\end{equation}

\head{The net.} Take all pairs $(R,F)$ with $R\in\N$ and $F:\N\to\N$ satisfying $F(r)>r$ for every $r$. Order the pairs by the product order, using pointwise comparison of functions. This set is directed by taking maxima. Set
\[
                   x_{R,F}=e_{(R,F(R),F(R)+1)} .
\]
For each $p$ and $\varepsilon>0$, take $R_0$ large and a single function $F_0$ with $C_{r+1}/F_0(r)<\varepsilon/4$ for every $r$. Require $R_0\ge k_1$ and $C_1/R_0<\varepsilon/4$. For every $(R,F)\ge(R_0,F_0)$ the quantity $\eta_p(R,(R,F(R),F(R)+1))$ is below $\varepsilon/2$. Apply \eqref{eq:eta} to any two terms in this tail. This proves the Cauchy property without any uniform bound on the constants $C_m$.

\head{Nonconvergence.} Let $\xi$ be the limit of this net in $\Eh$. Every fixed vertex coordinate is eventually zero as $R$ increases, and all edge coordinates vanish identically. Thus the only possible limit in $E$ is zero. But $\tr x_{R,F}=1$ throughout, so $\widehat{\tr}(\xi)=1$ and $\xi\notin E$.
\newpage
\topic{3. Where the coordinate limits lie}
For $z\in\Eh$ write $Jz=(u,b)$ for its coordinate array. Each $b_r$ belongs to $\ell^1(I_r,\gamma_r)$ because the map to that Banach space extends to the completion. Each coordinate of $\Phi_i(Jz)$ is the extension of the corresponding coordinate on $E$, by the incident-mass estimate. We have $Jx=x$ on $E$ and $J\xi=0$. We first show that $J$ takes values in $E$.

\head{Claim.} For every bounded $B\subset\Eh$, the arrays in $\mathcal B=J(B)$ are contained and bounded in a single $E_n$. Taking $B=\{z\}$ gives $Jz\in E$. Taking $B\subset E$ proves regularity.

\head{Rule for the diagonal tests.} Whenever a supremum of finite sums of absolute values of continuous coordinates, with fixed weights, defines a continuous seminorm on $E$, the same supremum is bounded on $\mathcal B$. Indeed each finite expression is dominated on $\Eh$ by the continuous extension of the seminorm, by density. This applies to coordinates of $\Phi_i$ as well. This reasoning requires no bounded tail of a net approximating a point of $\Eh$.

\head{Step 1. Edge norms.} For some $n$ we have $\sup_{\mathcal B}\sum_{r\ge n}\|b_r\|_1/r<\infty$. Otherwise, for each $l$ choose a finite set of edges in layers $r\ge l$ on which the sum exceeds $l$ for some member of $\mathcal B$. The supremum over $l$ of these finite sums is continuous on $E$. On $E_m$ the terms with $l\ge m$ are bounded by $q_m$ and the remaining terms are finitely many continuous expressions. This contradicts the rule. Each $b_r$ is bounded in its $\gamma_r$ norm on $\mathcal B$, so $q_n$ is bounded there.

\head{Step 2. Large weights.} For each $i\ge n$ there is $M_i\ge1$ with
\begin{equation}
 \sup_{x\in\mathcal B}\sum_{d_i(v)>M_i}d_i(v)|(\Phi_i x)(v)|<\infty .
 \label{eq:large}
\end{equation}
Otherwise choose finite $F_l\subset\{d_i>l\}$ with the sum over $F_l$ exceeding $l$ for some member of $\mathcal B$. On $E_m$ with $m\le i$, all tests are dominated by $\|\Phi_i\|_{d_i}$. For $m>i$ and $l\ge m$ no vertex of $F_l$ belongs to a layer $i\le r<m$, since then $d_i\le r<m$. Thus $\Phi_i=\Phi_m$ there, and $d_i\le d_m$. Again the supremum is continuous and gives a contradiction.

\head{Step 3. The remaining mass.} Fix $i\ge n$. For each $j\ge i$ put $U_j=\{v:d_j(v)>M_j\}$. By Step~2 and the identity relating $\Phi_i$ and $\Phi_j$,
\[
 \sum_{v\in U_j}|(\Phi_i x)(v)|
 \le \frac{1}{M_j}\sum_{v\in U_j}d_j(v)|(\Phi_j x)(v)|
         +2\sum_{i\le r<j}\|b_r\|_1 .
\]
For each fixed $j$ this is uniformly bounded on $\mathcal B$, by Steps~1 and~2. Choose $j>\max(i,M_i)$ and then $k>\max(j,M_j)$. Outside $U_i\cup U_j\cup U_k$,
\[
            a\le d_i\le M_i<j,\qquad
            c\le d_j\le M_j<k,\qquad h=d_k\le M_k .
\]
Only finitely many triples remain. Their coordinates are bounded on $\mathcal B$ by continuity. Hence $\|\Phi_i x\|_1$ is uniformly bounded. On $V\setminus U_i$ we have $d_i\le M_i$, and on $U_i$ we use \eqref{eq:large}. This proves the required bound on $\|\Phi_i x\|_{d_i}$ for each $i\ge n$.

\head{Decomposition and proof outline.} Since $J$ fixes $E$, every $z\in\Eh$ has the unique algebraic decomposition $z=Jz+(z-Jz)$ in $E\oplus\ker J$. The map $J:\Eh\to E$ is bounded on bounded sets but discontinuous, since it fixes the dense subspace $E$ and annihilates $\xi\ne0$. Section~4 proves that $\ker J=\K\xi$. Section~5 shows that no bounded net in $E$ can converge to a nonzero element of $\ker J$.
\newpage
\begingroup
\setlength{\parskip}{3pt}
\topic{4. The kernel of the coordinate map}
We prove $\ker J=\K\xi$. Fix $L\in E'$ and put $\lambda=\widehat L(\xi)$, $T=L-\lambda\tr$. Write $A(v)=T(e_v)$, $D_r(v,w)=T(e^r_{vw})$, and $\Delta A(v,w)=A(v)-A(w)$. Use the estimates of Section~2 with $p=|T|$ and $k=k_1$. Since $T(x_{R,F})\to0$, \eqref{eq:eta} and the individual unit-vector estimates give
\begin{align}
 |A(v)|&\le C_1 k\,d_k(v),\qquad |D_r(v,w)|\le C_1/r\quad(r\ge k),\label{eq:global}\\
 |D_r-\Delta A|&\le C_{r+1}\gamma_r\quad(r\ge1),\qquad
 |A(v)|\le C_1/r+C_{r+1}/d_{r+1}(v)\quad(v\in V_r,\ r\ge k).
 \label{eq:local}
\end{align}
For the first inequality in \eqref{eq:local}, apply $T$ to $e^r_{vw}-e_v+e_w$ in step $r+1$. For the second, fix $v$ and let $e_w=x_{R,F}$ in \eqref{eq:eta}. Both $T(x_{R,F})$ and $\eta_p(R,w)$ tend to zero.

\head{Truncation.} Choose $m_r\ge r C_{r+1}$ for $r\ge k$. For $j\ge k$, let $G_j$ consist of vertices satisfying $d_{r+1}(v)\le m_r$ at every incident level $r>j$. On finite arrays define $T_j$ by coefficients
\[
             A_j=\cut{G_j} A,\qquad D_{r,j}=\cut{\{r\le j\}}D_r .
\]
\head{Uniform bounds.} For each fixed $r$ there is $K_r$ independent of $j$ with
\begin{equation}
                     |D_{r,j}-\Delta A_j|\le K_r\gamma_r .
 \label{eq:resid}
\end{equation}
If $r\le j$ and $v\in V_r$ does not belong to $G_j$, it has a later level $t>j$ with $d_{t+1}(v)>m_t$. Necessarily $t=d_{r+1}(v)$ because there are just two levels. Thus $|A(v)-A_j(v)|\le(C_1+1)/d_{r+1}(v)$ by \eqref{eq:local}. Apply this at both endpoints. If $r>j$, then $D_{r,j}=0$ and a retained endpoint has $d_{r+1}\le m_r$ and $d_k\le r$. Hence $|A_j(v)|\le C_1 k r m_r/d_{r+1}(v)$, proving \eqref{eq:resid}.

\head{Equicontinuity.} For any $l\ge k$ and any finite array $x$,
\begin{equation}
 T_j x=\pair{A_j}{\Phi_l x}+
 \sum_{r<l}\pair{D_{r,j}-\Delta A_j}{b_r}
 +\sum_{r\ge l}\pair{D_{r,j}}{b_r}.
 \label{eq:expand}
\end{equation}
Here $\langle\cdot,\cdot\rangle$ denotes bilinear pairing. On $E_m$ take $l=\max(m,k)$. The first term is bounded by $C_1 k\|\Phi_l x\|_{d_l}$ and the last by $C_1q_m(b)$. In the middle sum use \eqref{eq:resid} for $r<m$ and $\|b_r\|_{\gamma_r}\le 2r q_m(b)$ for $m\le r<l$. Only finitely many $K_r$ occur, all independent of $j$. Hence $|T_j x|\le C'_m p_{m,l}(x)$ uniformly in $j$. By density the extensions on successive steps agree, and $\sup_j|T_j|$ is continuous on $E$.

\head{Passage to the completion.} For each finite array $y$, eventually $T_j y=Ty$, since a vertex has only two exchange levels. To pass to $z\in\Eh$ set $q=|T|+\sup_j|T_j|$. For any finite $y$,
\[
 |\widehat T_j z-\widehat T z|\le \widehat q(z-y)+|T_j y-Ty|.
\]
By density, $\widehat T_j z\to\widehat T z$ for every $z\in\Eh$.

\head{Vanishing on the kernel.} In \eqref{eq:expand} take $l=j+1$. The last sum vanishes. The map $\cut{G_j}\Phi_{j+1}$ into $\ell^1(V,d_{j+1})$ is continuous on $E$. This follows directly for $m\le j+1$. On $E_m$ for $m>j+1$, use
\[
 \|\cut{G_j}\Phi_{j+1}x\|_{d_{j+1}}\le \|\Phi_m x\|_{d_m}
       +\sum_{j<r<m}r m_r\|b_r\|_{\gamma_r}.
\]
Indeed, at an incident vertex in $G_j$, $d_{j+1}\le r$ and $d_{r+1}\le m_r$. All coordinates of this map and of the edge maps vanish on $\ker J$ after extension. Thus \eqref{eq:expand} gives $\widehat T_j=0$ on $\ker J$, and the same holds for $\widehat T$. For every $L\in E'$ and $z\in\ker J$,
\[
            \widehat L(z)=\widehat L(\xi)\,\widehat{\tr}(z).
\]
The dual of $\Eh$ consists of the extensions of $E'$ and separates points. Since $J\xi=0$ and $\widehat{\tr}(\xi)=1$, this proves the assertion.
\endgroup
\newpage
\topic{5. Bounded Cauchy nets and the two cutoffs}
By Sections~3--4, $\Eh=E\oplus\K\xi$ algebraically. Let $(y_\alpha)$ be a bounded Cauchy net in $E$ and let $z$ denote its limit in $\Eh$. Set
\[
                 x_\alpha=y_\alpha-Jz,\qquad w=z-Jz\in\ker J.
\]
Then $x_\alpha\to w$ in $\Eh$. Since $Jw=0$, continuity of the extended maps gives
\begin{equation}
 \|b_r(x_\alpha)\|_{\gamma_r}\longrightarrow0\quad\text{for each fixed }r,
 \qquad (\Phi_i x_\alpha)(v)\longrightarrow0\quad\text{for each fixed }i,v .
 \label{eq:null}
\end{equation}
By Section~3 the translated net is bounded in some $E_n$. Write $B_i=\sup_\alpha\|\Phi_i x_\alpha\|_{d_i}<\infty$ for $i\ge n$. Since $w=\widehat{\tr}(w)\xi$, it suffices to show $\tr x_\alpha\to0$.

\head{One cut.} For $r\ge n$ and a fixed $P>0$ put $D_r(P)=\{v\in V_r:d_{r+1}(v)>P\}$. For $n\le s<r$, any endpoint in $D_r(P)$ incident at $s$ satisfies $d_{s+1}\le r$. At layer $r$, edges inside the cut cancel in the signed sum, and each crossing edge has an endpoint with $d_{r+1}\le P$. Consequently, for $x\in E_n$,
\begin{align}
 \left|\sum_{v\in D_r(P)}(\Phi_n x)(v)\right|
 &\le \frac{\|\Phi_{r+1}x\|_{d_{r+1}}}{P}
       + r\sum_{s=n}^{r-1}\|b_s\|_{\gamma_s}
       + P\|b_r\|_{\gamma_r}.
 \label{eq:cut}
\end{align}
Indeed, use $\Phi_n=\Phi_{r+1}-\sum_{s=n}^r\dd b_s$. All these layers are absolutely summable without weights on $E_n$, so cancellation is legitimate. In detail, the contribution of an edge $(v,v')$ at layer $s$ involves the factor $\cut{D_r(P)}(v)-\cut{D_r(P)}(v')$. For a crossing edge its absolute value is $1$, bounded by $r\gamma_s(v,v')$ if $s<r$, and by $P\gamma_r(v,v')$ if $s=r$. For $x=x_\alpha$ the last two terms in \eqref{eq:cut} tend to zero for fixed $r,P$ by \eqref{eq:null}.

\head{The order of choices.} For a given $\varepsilon>0$, choose integers $n\le M<R<S$ successively so that
\[
 \frac{B_n}{M}<\varepsilon,\qquad
 \frac1R\sum_{r=n}^M B_{r+1}<\varepsilon,\qquad
 \frac1S\sum_{r=M+1}^R B_{r+1}<\varepsilon.
\]
Use the two finite families
\[
                 D_r(R)\quad(n\le r\le M),\qquad
                 D_r(S)\quad(M<r\le R).
\]
They are pairwise disjoint. A vertex lying in two cuts would have a first level $a$ whose next entry $c$ exceeds $R$, whereas both selected levels are at most $R$.

Outside these cuts only finitely many vertices have $d_n\le M$. If $c<n$ then $h\le M$. If $a<n\le c$, then $c\le M$ and $h\le R$. If $n\le a$ then $a\le M$, so $c\le R$ and then $h\le S$. These are all possibilities.

\head{Conclusion.} Sum \eqref{eq:cut} over the cuts. The remaining finite part tends to zero by \eqref{eq:null}, and the rest has absolute mass at most $B_n/M$. Thus $\limsup_\alpha|\tr x_\alpha|\le3\varepsilon$. Since $\varepsilon$ was arbitrary, $\widehat{\tr}(w)=0$. Hence $w=0$ and $z=Jz\in E$. The original net therefore converges in $E$ with its given topology. This proves quasi-completeness. The net of Section~2 proves incompleteness. \hfill$\square$
\newpage
\topic{6. Consequences}
\head{No bounded tail.} Every tail of the net in Section~2 contains terms with $R$ arbitrarily large. For fixed $n$, if $R\ge n$ then $\|\Phi_n x_{R,F}\|_{d_n}=R$. By Section~3 no tail is bounded in $E$. Even selecting one value $F(R)$ in each row cannot give a Cauchy sequence, since such a sequence would be bounded. The dependence of the lower thresholds on the entire function $r\mapsto C_{r+1}$ is essential.

\head{The bornologification of the completion.} Write $z=Jz+\tau(z)\xi$ for $z\in\Eh$. Since $\widehat{\tr}(\xi)=1$,
\[
               \tau(z)=\widehat{\tr}(z)-\tr(Jz).
\]
Section~3 shows that $J$ maps bounded subsets of $\Eh$ to bounded subsets of $E$. Thus $\tau$ is bounded on bounded sets. It is discontinuous because it vanishes on the dense subspace $E$ but $\tau(\xi)=1$. Consequently $\Eh$ is not bornological.

The linear maps
\[
 E\times\K\longrightarrow\Eh,\quad(x,t)\longmapsto x+t\xi,
 \qquad
 \Eh\longrightarrow E\times\K,\quad z\longmapsto(Jz,\tau(z))
\]
are mutually inverse and preserve bounded sets. As an inductive limit of metrizable locally convex spaces, $E$ is bornological. So is $E\times\K$. Thus the bornologification of $\Eh$ is isomorphic to $E\times\K$.

\head{Three distinctions in the proof.}
\begin{enumerate}
\item In Section~3 each diagonal test has its own continuous seminorm. Its extension can be evaluated at any point of the completion. This does not require a bounded tail of a Cauchy net representing that point.
\item In Section~4 the constants $K_r$ may depend on the level $r$. A fixed step requires only finitely many of these constants. Uniformity in the truncation index $j$ is what permits passage to the completion.
\item In Section~5 the cuts control signed sums. Individual edges need not have small unweighted norm. The bound at the current level uses the endpoint outside the cut. The second threshold is chosen after the first finite range has been fixed.
\end{enumerate}

\begingroup
\section*{Authors' addresses}
\footnotesize\raggedright
\newcommand{\authoraddress}[3]{%
  \noindent\begin{minipage}[t]{0.49\linewidth}
    \raggedright\textbf{#1}\par
    #2\par
    \href{mailto:#3}{\nolinkurl{#3}}
  \end{minipage}\ignorespaces}
\newcommand{\valenciaaddress}{%
  Institut Universitari de Matemàtica Pura i Aplicada (IUMPA)\\
  Universitat Politècnica de València\\
  Camí de Vera, s/n, 46022 València, Spain}
\newcommand{\trieraddress}{%
  Fachbereich IV -- Mathematik\\
  Universität Trier\\
  54286 Trier, Germany}

\authoraddress{Angela A. Albanese}
  {Dipartimento di Matematica e Fisica “E. De Giorgi”\\
   Università del Salento\\
   C.P. 193, 73100 Lecce, Italy}
  {angela.albanese@unisalento.it}\hfill%
\authoraddress{José Bonet}
  {\valenciaaddress}
  {jbonet@mat.upv.es}\par\medskip

\authoraddress{Leonhard Frerick}
  {\trieraddress}
  {frerick@uni-trier.de}\hfill%
\authoraddress{Alfred Peris {(corresponding author)}} 
  {\valenciaaddress}
  {aperis@mat.upv.es}\par\medskip

\authoraddress{Sven-Ake Wegner}
  {Department of Mathematics\\
   Universität Hamburg\\
   Bundesstraße 55, 20146 Hamburg, Germany}
  {sven.wegner@uni-hamburg.de}\hfill%
\authoraddress{Jochen Wengenroth}
  {\trieraddress}
  {wengenroth@uni-trier.de}\par\medskip
\endgroup
\end{document}